\documentclass{amsart}
\usepackage{amssymb}
\usepackage{pgf,tikz,pgfplots}
\pgfplotsset{compat=1.15}
\usepackage{mathrsfs}
\usetikzlibrary{arrows}
\usepackage{currfile}
\usepackage{xcolor}
\usepackage[normalem]{ulem}
\date{\today, \currfilename}

\title[Solutions to a polynomial congruence]{Solutions to the polynomial congruence $f_1(x_1)+\cdots +f_n(x_n) \equiv c$ mod $q$ with restricted variables}

\author{T. Cochrane}
\address{ Dept of Mathematics\\
          Kansas State University\\
          Manhattan, KS 66506}
\email{cochrane@math.ksu.edu} 
\author{K. Kydoniatis}
\address{Dept of Mathematics and Statistics\\
		University of Wyoming\\
		Laramie, WY 82070}
\email{kostas.kydoniatis@uwyo.edu}
\author{M. Ostergaard}
\address{Dept of Mathematical Sciences\\
		 University of Southern Indiana\\
		 Evansville, IN 47712}
\email{m.ostergaard@usi.edu} 
\author{C. Spencer}
\address{ Dept of Mathematics\\
          Kansas State University\\
          Manhattan, KS 66506}
\email{cvs@ksu.edu} 
\author{K. Wilson}
\address{Dept of Mathematics\\
		University of Nebraska-Lincoln\\
		Lincoln, NE 68588}
\email{kwilson46@unl.edu}

\newcommand{\comments}[1]{}

\begin{document}

\date{\today}
\begin{abstract} Let $k, n$ be a positive integers,   $\varepsilon>0$, with    $$
n> \max\{\tfrac 43 k^42^{\frac {38}{17}k}, \ 4k(k-1)/\varepsilon\}. 
  $$
We prove that there exists a constant $c(\varepsilon,k)$ such that
for any positive integer $q$, integer $c$, and integer polynomials $f_1(x_1), \dots, f_n(x_n)$, each of degree $k$, satisfying a standard hypothesis,   any
 cube of edge length at least $c(\varepsilon,k)q^{\frac 1k+\varepsilon}$ contains a solution to the congruence
 \begin{equation} \label{diagfcong}
f_1(x_1) + f_2(x_2) + \cdots + f_n(x_n) \equiv c \pmod q.
\end{equation}

\end{abstract}

\newtheorem{theorem}{Theorem}[section]
\newtheorem{corollary}[theorem]{Corollary}
\newtheorem{lemma}[theorem]{Lemma}
\newtheorem{proposition}[theorem]
{Proposition}
\newtheorem{conjecture}[theorem]{Conjecture}

\theoremstyle{definition}
\newtheorem{definition}[theorem]{Definition}

\newtheorem{question}[theorem]{Question}
\newtheorem{example}[theorem]{Example}
\newtheorem{remark}[theorem]{Remark}

\numberwithin{equation}{section}

\maketitle

\section{Introduction}

Let $q,$ $n,$ and $k$ be positive integers, $c$ be an integer, and $f_1(x), \ldots, f_n(x) \in \mathbb{Z}[x] $ be polynomials of degree $k$.  Consider the congruence
\begin{equation} \label{diagfcong}
f_1(x_1) + f_2(x_2) + \cdots + f_n(x_n) \equiv c \pmod q.
\end{equation}
For integers $c_i$ and positive integer $B$, let $\mathcal{B}$ be the box of integer points
\begin{equation} \label{Cube}
\mathcal{B} := \{\underline{x} \in \mathbb{Z}^n: c_i+1 \le x_i \le c_i +B, 1 \le i \le n\}.
\end{equation}
We call $\mathcal{B}$ a cube of edge length $B$.
Our interest is giving conditions under which any cube of edge length $B$ contains a solution of \eqref{diagfcong} for arbitrary $c$.  For $f(x) \in \mathbb Z[x]$ and any prime $p$, let $\deg_p f$ denote the degree of $f$ reduced mod $p$.  
We say $f$ is {\it constant mod $p$} if it is constant as a function mod $p$, for example $f(x)=x^p-x+a$ or $g(x)=px^k+a$. 
 We say that $f$ is of {\it standard type} for a given prime $p$ if $f$ is non-constant mod $p$, and the leading coefficient of $f$ is not divisible by $p$, that is $\deg_pf=\deg f$. In this paper we assume the following:
\vskip .05in
$\bullet$ {\it Standard hypothesis}: For any prime $p|q$, the $f_i$ in \eqref{diagfcong} are of standard type

\hskip .25in with respect to $p$.

\vskip .05in
\noindent If the $f_i$ are all constant  mod $p$ for some $p|q$, then plainly \eqref{diagfcong} cannot be solved for all $c$ no matter how large $n$ is. The assumption that $\deg_p f=\deg f$ for $p|q$ is imposed  for simplicity. 

 In \cite{cosCD}, the authors addressed the case of a diagonal congruence
\begin{equation} \label{diagcong}
a_1x_1^k+ \cdots +a_nx_n^k \equiv c \pmod q,
\end{equation}
and  
    showed that there exists a constant $N(k)$ such that if $n>N(k)$ then for any $a_i$ coprime to $q$,  any cube with $B > \max \{q^{1/k}, k\}$ contains a solution of \eqref{diagcong}. This was generalized to arbitrary polynomials $f_i(x)$ satisfying the standard hypothesis in
  \cite{cks}. The size $q^{1/k}$ is well known to be optimal. The methods used in \cite{cosCD} did not allow for
a permissible value of $N(k)$ to be easily computed. 

 For prime moduli $p$ the size of $N(k)$ was made explicit in \cite{cosDC} for $B$ slightly larger than $p^{1/k}$.  It was shown  that for any $\varepsilon>0$ there exists a constant $c_0(\varepsilon,k)$ such that for
\begin{equation} \label{diaglb} 
n>\max\{k(k-1)^2,\ k/\varepsilon\},
\end{equation}
and $p \nmid a_i$ for all $i$,  there exists a solution to \eqref{diagcong} mod $p$ in any cube with
 $B \ge c_0(\varepsilon,k)\, p^{\frac 1k+\varepsilon}$. 
The proof in \cite{cosDC} can be  generalized to arbitrary $f_i$ without any changes since the Weyl sum bound only depends on the leading coefficient of the $f_i$. 
Here we
generalize the result to arbitrary moduli. Our main theorem is the following.

  \begin{theorem} \label{main} For any positive integer $k$ and $\varepsilon>0$, there exists a constant $c(\varepsilon, k)$ such that if
$$  
n> \max\{\tfrac 43 k^42^{\frac {38}{17}k}, \ 4k(k-1)/\varepsilon\}, 
  $$
   and  $f_1(x)$, \dots, $f_n(x)$ are $k$-th degree polynomials satisfying the standard hypothesis, then
 any  cube $\mathcal B$ with edge length $B \ge c(\varepsilon, k)\, q^{\frac 1k +\varepsilon}$ contains a solution to \eqref{diagfcong}. 

\end{theorem} 
\noindent In particular, there is a constant $c(k)$ such that for $n> \tfrac 43 k^42^{\frac {38}{17}k}$,  any cube of side length $B \ge c(k) q^{\frac 1k +\varepsilon_k}$,  contains a solution to \eqref{diagfcong}, where $\varepsilon_k= 3/(k^2 2^{38k/17})\approx .034, .0032, .00038, .000052,...$ for $k=2,3,4,5,...$. 

The number of variables required for general $f_i$ is much larger than the number in \eqref{diaglb} required for a diagonal congruence.
This is not surprising, since the number of variables required for the general congruence is much larger than the Waring number for a diagonal congruence. Indeed, there exist polynomials $f$ for which $2^k$ variables are required in order for the congruence
$$
f(x_1)+\cdots +f(x_n) \equiv c \pmod q,
$$
to be solvable for an arbitrary integer $c$.  We take up a discussion of the Waring number in the next few sections before addressing our main theorem.

\subsection{Notation}

For any polynomial $f(x)=\sum_{i=0}^k a_ix^i$, and positive integer $q$, we say $f$ is {\it primitive} with respect to $q$ if $\gcd(a_0,a_1,\dots, a_k,q)=1$. For prime $p$ we let $\deg_p f$ denote the degree of $f$ reduced mod $p$. $f$ is of {\it standard type} with respect to $p$ if $\deg_p f=\deg f \ge 1$. 
 
For integer $y$, we let $e_q(y)=e^{2\pi i y/q}$ and $S(f,q)=\sum_{x=0}^{q-1} e_q(f(x))$, a {\it complete} exponential sum. An {\it incomplete} exponential sum is one of the form $\sum_{x=0}^{B} e_q(f(x))$.

For any polynomials $f(x)$ and modulus $q$ we let $V(f,q)$ denote the set of values of $f$ mod $q$:  
$V(f,q)=\{c \pmod q: \text{$f(x) \equiv c \pmod q$ for some $x \in \mathbb Z$.\}}$

\section{Background on integer valued polynomials}

Hua \cite{hua} and Mit'kin \cite{mitkin86,mitkin89} studied the  problem of representing integers in the manner $f_1(x_1)+\cdots +f_n(x_n)=c$ where the $f_i$ are integer-valued polynomials over $\mathbb Q$. Hua restricted his attention to the case where all $f_i$ are the same. Now, any polynomial over $\mathbb Q$ of degree $k$ can be expressed uniquely in the manner 
\begin{equation} \label{binomeq}
f(x)=a_k \binom xk+a_{k-1}\binom x{k-1}+\cdots +a_0, \quad \quad \binom xi:= \frac {x\cdots (x-(i-1))}{i!},
\end{equation}
for some $a_i \in \mathbb Q$, and if $f(x)$ is integer valued, then the $a_i$ are in fact integers. 
 In order to represent all integers mod $p$ we impose the additional assumption that $p \nmid (a_1, \dots, a_k)$ for each of the $f_i$, that is, $f_i$ is not a constant polynomial mod $p$.  
 
\begin{lemma} Let $f(x) \in \mathbb Z[x]$ be a polynomial of degree $k$ with decomposition as in \eqref{binomeq}. Then $k!|a_k$. Moreover,
$f(x)$ is of standard type for a prime $p$  if and only if $p \nmid a_k/k!$ and $(a_k,a_{k-1},\dots, a_1,p)=1$.
\end{lemma}
\noindent Thus the results of Hua and Mit'kin apply to our situation.
\begin{proof} Suppose that $f(x) \in \mathbb Z[x]$, and that it has a decomposition as in \eqref{binomeq}. Then $f(x)$ is trivially integer valued and so the $a_i$ are integers.  In particular, the coefficient of $x^k$, $a_k/k!$, is an integer and so $k!|a_k$. 

If $f(x)$ is of standard type then the leading coefficient is not  divisible by $p$, that is, $p \nmid a_k/k!$.  Also, $f(x)$ is not constant mod $p$ and so we must have  $(a_k,a_{k-1},\dots, a_1,p)=1$. Indeed, if $p|a_i$ for $1 \le i \le k$, then for any integer $x$, we have $f(x) \equiv a_0$ mod $p$, contrary to assumption.

Conversely, suppose that $p \nmid a_k/k!$ and $(a_k,a_{k-1},\dots, a_1,p)=1$. We wish to show $f(x)$ is of standard type. The leading coefficient of $f(x)$ is $a_k/k!$, which is not divisible by $p$ as required. Next, suppose to the contrary that $f(x)$ is a constant function mod $p$, so that $f(x) \equiv f(0)\equiv a_0$ mod $p$ for all $x$. Then $g(x):=\frac {f(x)-a_0}{p}$ is  an integer valued polynomial with rational coefficients, and its decomposition of the sort  \eqref{binomeq} is
$$
g(x)=\frac {f(x)-a_0}p = \frac {a_k}p \binom xk+\cdots +\frac {a_1}p \binom x1.
$$
Since $g(x)$ is integer valued, the coefficients  must be integers, that is $p|a_i$ for $1 \le i \le k$, contrary to assumption.
\end{proof}
\comments{
\textcolor{green}{(Instead of dividing the coefficients here by $p$, would it be better to note that $f(x)-a_0$ reduced mod $p$ has $p$ roots and degree at most $p-1$, implying that it is the equivalent to the zero polynomial?)}
}

\section{Generalized Waring Number} 
 We define the generalized Waring number $G(k,q)$ for congruences of the type \eqref{diagfcong} to be the minimal $n$ such that for any polynomials $f_i(x)$ of degree $k$, $1 \le i \le n$,  satisfying the standard hypothesis, and any integer $c$, congruence \eqref{diagfcong} is solvable. 
Plainly, by the Chinese Remainder theorem,
$$
G(k,q)= \max_{p^m\|q} G(k,p^m), 
$$ 
and so we can restrict our attention to prime power moduli.
  Similarly we let $G(k,q,f)$ denote the same value where the $f_i$ are all required to equal a fixed polynomial $f$ of degree $k$.

For the diagonal congruence \eqref{diagcong}, with the $a_i$ coprime to $q$,  it was shown in \cite{cosH} that for odd $q$,  there exists a solution provided that $n \ge \lceil \frac p{p-1} k\rceil$, and that for even $q$ the same holds for $n \ge 4k$. Moreover this cannot be improved on if $(p-1)|k$ for some $p|q$ on account of the fact that in this case, the monomial $x^k$ is identically 1 mod $p$ on the set of reduced residues mod $p$. If we impose the extra condition that $(p-1)\nmid k$ for all $p|q$, so that $x^k$ is non-constant mod $p$ on the set of reduced residues, the number of variables can be substantially reduced. In this case,
the authors of \cite{csw} proved that one only needs $n>C(\epsilon,k) k^{1/\phi(T)+\epsilon}$, where $T=\min_{p|q} t_p(k)$ with $t_p(k)$ denoting the number of nonzero $k$-th powers mod $p$.

 For congruences of the general kind \eqref{diagfcong},  many more variables may be required if $q$ contains a prime factor less than $k$. 
 Hua \cite{hua} noted  that for certain polynomials $H_k(x)$ of degree $k$ (see \eqref{Huadisplay})  we have $G(k,2^k,H_k) = 2^k-1$ for odd $k$, and $G(k,2^{k+1},H_k) =2^k$ for even $k$. Indeed, the polynomial constructed satisfies
 \begin{equation} \label{huaexample}
H_k(x) \equiv \begin{cases}
0 \pmod {2^k}, & \text{if $x \equiv 0$ mod 2;}\\ 1 \pmod {2^k}, & \text{if $x \equiv 1$ mod 2.}
\end{cases}
\end{equation}
For $k$ even, the same $H_k(x)$ takes on three values mod $2^{k+1}$, namely $\{0,1, 2^k+1\}$. Since $2^k$ cannot be represented as a sum of $2^k-1$ of these values, one obtains $G(k,q,H_k)= 2^k$ for $q=2^{k+1}$. He also established  \cite[Lemma 3.4]{hua} that for any $f$ of the sort \eqref{binomeq} with $(a_1,\dots, a_k,p)=1$ one has $G(k,p^m,f) \le (k-1)2^{k+1}$ uniformly for any prime power $p^m$.

  Mit'kin \cite[Proposition 8, Corollary 2]{mitkin86}  showed in fact that for any prime power $p^m$,  $G(k,p^m,f)  \le  2^k-2\{k/2\}$ for $k \ge 4$, which by the example of Hua is best possible. (Note, $2\{k/2\}=0$ for $k$ even, 1 for $k$ odd.)  For odd prime powers $p^m$ he established a stronger bound \cite[Proposition 8]{mitkin86}: With $\gamma:=\lfloor \frac {k-1}{p-1}\rfloor+1$,
 \begin{equation} \label{mitkinGkub1}
G(k,p^m,f) \le \begin{cases} 
p,  & \text{if } p = k + 1, \\
p^\gamma - 1,  & \text{if } p - 1 \mid k, \ p \mid k - 1, \\
p^\gamma + p - 1,  & \text{if } p - 1 \mid k, \ p \nmid k - 1, \ p \neq k + 1, \\
\max(p^\gamma - 2, p - 1),  & \text{if } p - 1 \nmid k.
\end{cases}
\end{equation}
In
 \cite[Theorem]{mitkin89}, he generalized the result to the case of different $f_i$ showing in the course of proving the main theorem  that for odd $p$, 
\begin{align} \label{mitkinGkub}
G(k,p^m) \le \begin{cases} 2k, & \text{for $p>k \ge 2$;}\\
 p^{\lfloor \frac {k-1}{p-1}\rfloor +\lfloor \frac {\log(k-1)}{\log p}\rfloor}, & \text{for $p \le k$};
\end{cases}
\end{align}
 and for $p=2$, $G(k,2^m) \le 2^{k+1+\lfloor \log_2(k-1)\rfloor} \le (k-1)2^{k+1}$.  In Theorem \ref{Gkpmub} we improve the bound in \eqref{mitkinGkub} for $p>k$, obtaining $G(k,p^m) \le 2k-1$. 
As a consequence of \eqref{mitkinGkub} we readily derive  the following.

\begin{theorem} For any odd prime power $p^m$ we have $G(k,p^m) \le 2^k$.   For $p=2$ and any positive integer $m$ we have $G(k,2^m) \le (k-1)2^{k+1}$.
\end{theorem}

\noindent For $p=2$ Mit'kin proves with further effort  that $G(k,2^m) \le 2^k$ for $k$ sufficiently large although he does not determine how large $k$ must be. 
In the proof, we let $V(f,q)$  denote the set of values of $f(x) \mod q$.

\begin{proof} 
  The bound in \eqref{mitkinGkub} for odd $p$ is less than $2^k$ except when $p=3$ and $k=11$. For $p>k\ge 2$ this assertion is derived from the fact that $2k\leq 2^k$ for $k\geq 2$. Suppose now that $p \le k$, so that the second bound in \eqref{mitkinGkub} holds.
    For $p=3$ and small values of $k$ we have the following:  
{\tiny \begin{center}
  \begin{tabular}{ |c |c| c| c |c| c| c| c| c| c| c| c| c| c|}
    \hline k & 3 &4 &5 &6 & 7 & 8& 9  &10 &11 & 12 & 13 &14 \\ \hline
  $3^{\lfloor \frac {k-1}{p-1}\rfloor +\lfloor \frac {\log(k-1)}{\log p}\rfloor}$  & 3 & 9 &27 &27 &81 &81 &243 &7029 &2187 & 2187 &6561 &6561  \\\hline
  $2^k $ &8 & 16 &32 &64 &128 &256 &512 &1024 &2048 & 4096 &8192 &16384 \\
   \hline
  \end{tabular}\end{center}}
\noindent Thus the assertion holds for $p=3$, $k \le 14$, except when $k=11$. For all remaining cases with $p \le k$ (that is, $p=3$ and $k \ge 15$, or $p \ge 5$) we observe that
   \begin{align*}
  p^{\lfloor \frac {k-1}{p-1}\rfloor +\lfloor \frac {\log(k-1)}{\log p}\rfloor} \leq p^{ \frac {k-1}{p-1} +\frac {\log(k-1)}{\log p}} = (k-1)p^\frac {k-1}{p-1}.
  \end{align*}
  To show that $(k-1)p^\frac {k-1}{p-1} < 2^k$ we rather show that the function $$f(k,p) = p^\frac{1}{p-1}\left ( {2}/{p^{\frac{1}{p-1}}} \right )^k -k+1$$ is strictly positive on our range of $p$ and $k$. This is achievable due to the fact that the function is increasing in both $p$ and $k$ in our range and $f(15,3) \approx 0.98$ while $f(2,5)\approx 1.67$ 
   
 For $p=3$ and $k=11$, we  derive from lemmas in  \cite{mitkin89} the sharper bound, $G(k,3^m) \le \frac 12(3^7-1)=1093<2^{11}$, as follows.
  
   Suppose that $f(x)$ is a polynomial of degree $k=11$, of standard type for $p=3$. Following Mit'kin, put $r:=\lfloor \frac {\log (k-1)}{\log p}\rfloor +1=3$ and let $\gamma$ be the maximal positive integer such that 
$f(x+p^3) \equiv f(x)$ mod $p^\gamma$ for all integers $x$ (thus $f(x+p^3) \not\equiv f(x)$ mod $p^{\gamma+1}$ for some $x$). By \cite[Lemma 3]{mitkin89},  $\gamma \le 
 \lfloor \frac {k-1}{p-1}\rfloor +r-1= 7$. Now, by \cite[Lemma 4]{mitkin89},  $3^\gamma$ is the launch point for Hensel lifting, that is, for any positive integer $m$,  $G(k,3^m) \le G(k,3^\gamma)$.  If $\gamma \le 6$ then the bound in Lemma \ref{Gkqub11} below gives $G(k,3^\gamma) \le 3^\gamma-1 <2^{11}$.
 
 Suppose now that $\gamma=7$.
  Combining \cite[Lemma 9]{mitkin89} and \cite[Lemma 10]{mitkin89} we see that since $p-1 \nmid k$, $f(x)$ takes on at least three distinct values mod $p^{6}$ and therefore at least three distinct values mod $p^7$.  Let $V=V(f, p^7)$ denote the set of values of $f(x)$ mod $p^7$. Then $V$ contains at least three elements,  at least two of which are distinct  mod $3$. By \cite[Lemma 8]{mitkin89} (an extension of the Cauchy-Davenport-Chowla inequality), it follows that for any subset  $W$ of $\mathbb Z_{p^7}$,
$|W+V| \ge \min\{|W|+2, p^7\}$. Applying this inductively to the value sets $V_i$ of the different $f_i$ we see that the $n$-fold sumset  $V_1+\cdots +V_n= \mathbb Z_{p^7}$ provided that $3+2(n-1) \ge  p^{7}$, that is $n \ge \frac 12(p^{7}-1)$. Thus $G(k,3^7) \le \frac 12(3^7-1)<2^{11}$. 
\end{proof}

\section{The Waring number for special moduli}   If the modulus $q$ is square-free or more generally, all of the prime divisors $p$ of $q$ of multiplicity  greater than one satisfy $p \ge k$, then we can dramatically reduce the Waring number. 
 
We start with following modest improvement on  a result of Mit'kin \cite[Corollary 1]{mitkin89}, $G(k,p) \le 2k-1$  for $p \ge k$. 
\begin{lemma} \label{Gkplem}
 For $p \ge k \ge 2$ we have $G(k,p) \le (p-1)/\lfloor p/k \rfloor \le 2k-2$.
\end{lemma}

\begin{proof} For any value $c$, the congruence $f_i(x) \equiv c$ mod $p$ has at most $k$ solutions and so writing $p=\ell k+r$ with $1  \le r \le k-1$, it follows that $|V(f_i,p)| \ge \ell+1$. Thus, by the Cauchy-Davenport inequality, $G(k,p) \le s$ provided that
$
s(\ell+1)-(\textcolor{green}{s}-1) \ge p,
$
that is 
$
s \ge (p-1)/\ell= (p-1)/\lfloor p/k \rfloor.
$

For the second inequality we need to show that $(p-1)/\ell \le 2k-2$, that is, $\frac {(p-1)k}{p-r} \le 2k-2$.
Now, since
$p-r \geq k$ we have
$(k-2)/k \geq (k-2)/(p-r) \geq (r-1)/(p-r)$. 
Thus, $(k-2)(p-r) \geq  (r-1)k$, and after adding $(p-r)k$ to both sides, we get
$(2k-2)(p-r) \geq (p-1)k$ as desired.
\end{proof}

To extend this bound to prime powers we make use of the following lifting result, following Mit'kin. 

\begin{lemma} If $p \ge k$ then for any positive integer $m$, $G(k,p^m) = G(k,p)$ or $G(k,p)+1$.
\end{lemma}

\begin{proof} Let $n=G(k,p)$ and $f_1, \dots, f_{n+1}$ be any polynomials over $\mathbb Z$ of standard type relative to $p$. Since $p \ge k$ we have $p> \deg f_i'$ and so 
$f_i'(x)$ is not identically zero as a function mod $p$ (any such polynomial is divisible by $x^p-x$ mod $p$). Let $x_1$ be any integer with $p \nmid f_1'(x_1)$, so that $x_1$ is a nonsingular solution of the congruence $f_1(x) \equiv f_1(x_1)$ mod $p$. Since $n=G(k,p)$, for any integer $c$ there exist integers  $x_2, \dots, x_{n+1}$ such that
$$
f_2(x_2)+ \cdots + f_{n+1}(x_{n+1}) \equiv c-f_1(x_1) \pmod p.
$$
 Then, by Hensel lifting, there exists an integer $x \equiv x_1$ mod $p$, satisfying $$
f_1(x) +f_2(x_2)+ \cdots +f_{n+1}(x_{n+1}) \equiv c \pmod {p^m},
$$
for any positive integer $m$. 
 Thus $G(k,p^m) \le G(k,p)+1$. 
\end{proof}

We also need one more lemma of Mit'kin.

\begin{lemma}\label{Gkqub11} \cite[Corollary 2]{mitkin89} For any positive integers $k\ge 2$ and $q$ with $q \ge 2$, we have $G(k,q) \le q-1$.
\end{lemma}

From the preceding lemmas, we immediately deduce the following, in particular recovering the upper bound in \eqref{mitkinGkub} for $p\ge k$.
\begin{theorem} \label{Gkpmub}  
  If $p\ge k$, then for any positive integer $m$ we have
  $$
  G(k,p^m) \le \min\{p,\  2k-1\}.
  $$
  \end{theorem}
  
\begin{corollary} Suppose that $k,q$ are positive integers  such that $p\ge k$ for all prime divisors $p$ of $q$. Then $G(k,q) \le 2k-1$. 
\end{corollary}

\begin{theorem} \label{specialWaring} Suppose that $k \ge 2$ and $q$ is a positive integer such that for any prime $p|q$ with $p^2|q$ we have $p \ge k$.  Then $G(k,q) \le 2k-2$.  In particular, this bound holds for any square-free $q$.
\end{theorem}

 \begin{proof} Suppose that $p\|q$. If $p \le k$ then by the preceding lemma, $G(k,p)\le p-1 \le k-1$.  If $p>k$, then by Lemma \ref{Gkplem}, $G(k,p) \le 2k-2$. Thus in both cases, $G(k,p) \le 2k-2$.  Suppose next that $p^2|q$. Then by assumption, $p \ge k$ and so again $G(k,p) \le 2k-2$.  The result for a general $q$ satisfying the hypotheses of the theorem follows from the Chinese Remainder Theorem.
\end{proof}

\section{Exponential sum bounds for prime moduli}

  For
any polynomial $f$ over $\mathbb Z$ of degree $k \ge 1$ and any prime $p$ with $f$ non-constant mod $p$, we have the bound of Weil \cite{weil},
\begin{equation} \label{weilub}
|S(f,p)| \le (k-1)\sqrt{p}.
\end{equation}
The bound is non-trivial for $p>(k-1)^2$.
One can derive from  \eqref{weilub} a Hua-type bound \cite[Lemma 4.3]{cochrane2024} valid  for any non-constant $f$ mod $p$:
\begin{equation}\label{huatypep}
|S(f,p)|  \le 1.619 \, p^{1-\frac 1k}.
\end{equation}

 For $p<k^2$ there are 
no good nontrivial bounds for $|S(f,p)|$. We offer here a couple weak elementary bounds for this range.   First, for any non-constant $f$ mod $p$ we have 
\begin{equation} \label{pexpsum1}
|S(f,p)| \le p \, \big( 1-\tfrac {16(p-1)}{p^4}\big).
\end{equation}
This is a special case of Theorem \ref{Sfqweakub1}. For $p$ slightly larger than $k$, we have the following improvement of \eqref{pexpsum1}.

 \begin{theorem} \label{stechkinlem} For any positive integer $k$,   prime $p>1.0284 k$ and polynomial $f(x)$ of degree $k$ such that $f(x)$ is not a constant function mod $p$,
\begin{equation}\label{stechkin} 
|S(f,p)| \le p \left(1-\frac {1/2}{k^2}\right).
\end{equation} 
For $p>1.0654k$ the constant $1/2$ can be improved to $1$.
For $p>2k$ the constant $1/2$ can be improved to $1.23$, and
for $p>3k$ improved to $1.46$.
\end{theorem}
\noindent In order to obtain a bound of the sort \eqref{stechkin} it is necessary for $p$ to be slightly larger than $k$ as the following examples illustrate.

\begin{example}\label{sfpextremal}
i) ) For $f(x)=x^{p-1}$, a two-valued function mod $p$, we see in the proof of Theorem \ref{Sfqweakub1} that 
\begin{align*}
|S(f,p)|= p \sqrt{1-4\tfrac {p-1}{p^2} \sin^2(\pi/p)} \approx p\, (1-\tfrac {4\pi^2}{p^3})\approx p\, (1-\tfrac {4\pi^2}{(k+1)^3}).
\end{align*}

ii)  Let $f$ be the 3-valued function,
$$
f(x):= \frac {x^p-x}{x(x-1)} \equiv \begin{cases} 0 \pmod p, & \text{for $x \neq 0,1$;}\\
1 \pmod p, & \text{for $x=0$;}\\ -1 \pmod p, & \text{for $x=1$.}\end{cases}
$$
Then
\begin{align*}
|S(f,p)|&=S(f,p)=p-2+e_p(1)+e_p(-1)=p-2+2\cos(\tfrac {2\pi}p)\\
&> p-2+2(1-\tfrac 12 (\tfrac {2\pi}p)^2)= p(1-\tfrac {4\pi^2}{p^3})=p(1-\tfrac {4\pi^2}{(k+2)^3}).
\end{align*}

iii) In comparison, for the 3-valued polynomial $f(x)=x^{\frac {p-1}2}$, we have
\begin{align*}
|S(f,p)|&= \sum_{x=0}^{p-1}e_p(x^{\frac {p-1}2})= 1+\tfrac {p-1}2 \Big(e_p(1)+e_p(-1)\Big)=1+(p-1)\cos(2\pi/p)\\
&> p- (p-1)\tfrac {2\pi^2}{p^2}> p(1-\tfrac {2\pi^2}{p^2})=p(1-\tfrac {2\pi^2}{(2k+1)^2})
\approx p(1-\tfrac {4.93}{k^2}).
\end{align*}
Thus a bound of the sort in Theorem \ref{stechkinlem} is best possible for $p$ as large as $2k$  (up to the constant $1/2$ on the $1/k^2$ term).  
\end{example}

\begin{proof} 
 For a fixed positive integer $k$, let
$$
R_k:=\max_{\substack {\text{$p$ prime}, f(x) \in \mathbb Z[x]\\ \deg(f)=k,\deg_p(f) \ge 1}} |S(f,p)|/p, \quad \quad M_k:= (1-R_k)k^2,
$$
where the maximum is over all primes $p$ and all polynomials of degree $k$ that are non-constant mod $p$.
Thus, $|S(f,p)| \le p\,(1-\frac {M_k}{k^2})$ for all non-constant mod $p$ polynomials of degree $k$.

The result is trivial for $k=1$ so we assume $k \ge 2$.
We first do a brute force computation of  $M_k$ for $2 \le k \le 6$. The Weil bound \cite{weil} for exponential sums gives 
$
|S(f,p)| \le (k-1)\sqrt{p} < p\, \big(1-\tfrac 1k\big)
$
for $p>k^2$, which is  stronger than the bounds given in the table below,
and so in doing the computation we may assume that $p<k^2$.
\begin{table}[h!]
\centering
\caption{Calculated Values of $R_k$ and $M_k$}
\label{tab:rk_mk_values}
\begin{tabular}{|c|c|c|c|c|c|}
\hline
$k$   & 2          & 3          & 4          & 5          & 6          \\ \hline
$R_k$ & 0.57735..    & 0.72360..    & 0.88242..    & 0.89242..    & 0.95278..    \\ \hline
$M_k$ & {1.69060..} & {2.48760..} & {1.88128..} & {2.68936..} & {1.69992..} \\ \hline
\end{tabular}
\end{table}

 The computation  establishes  \eqref{stechkin} for $k \le 6$,  as well as the improvements for $p>1.0654\, k$,  $p>2k$ and $p>3k$. For $k=2,4,6$,  the maximum value of $R_k$ is attained by the two-valued function $f(x)=x^k$ mod 3, 5, and 7 respectively (this is the case of equality in Lemma \ref{Sfqweakub1}.)
For $k=3,5$ the maximum is attained by the three valued functions $x^3+4x$ mod $5$, and $x^5+2x^3+4x$ mod $7$, respectively.

Assume henceforth that $k \ge 7$ and that $p \ge 1.0284 k$. Write
$$
p= \ell k +r, \quad \text{ $1 \le r<k$}, \quad \ell = \lfloor p/k\rfloor \ge 1.
$$
For fixed $c$, the congruence $f(x)\equiv c$ mod $p$ has at most $k$ solutions.  Thus, in the worst case, $f(x)$ takes on $\ell+1$ consecutive values, the first $\ell$ values taken on $k$ times each, and the last value taken on $r$ times, giving
\begin{align}
|S(f,p)| &\le |k\left(e_p(0)+ e_p(1)+ \cdots +e_p(\ell-1)\right) +re_p(\ell )| \notag \\ 
& =\left| k \tfrac {\sin(\pi \ell/p)}{\sin( \pi/p)} +re_p((\ell+1)/2)\right|:=|S^*(k,p)| \label{S*def}
\end{align}
It suffices to show that $|S^*|:=|S^*(k,p)|$ satisfies the bounds of the lemma.
Using Taylor approximations $\sin x \le x-\frac {x^3}6+\frac {x^5}{120}$, $\frac 1{\sin x} <\frac 1{x-x^3/6}$, $\cos x \le 1-\frac {x^2}2+\frac {x^4}{24}$ and $\sqrt{1-x} \le 1-x/2$, and setting $\lambda:=r/k$,  we obtain
\begin{equation} \label{S*}
|S^*| \le p\left(1-\frac 
{(1-\varepsilon)}{k^2}\cdot \frac{\pi ^{2}\ell (\ell +1)\left[\ell (\ell -1)+2\lambda (2\ell +1)\right]} {6(\ell +\lambda )^{4}} \right),
\end{equation} 
where $\varepsilon=\varepsilon(k,p) \to 0$ as $k, p \to \infty$.
For fixed $\ell$ the latter expression takes on its minimum value over $0 \le \lambda  \le 1$ at $\lambda=0$, and so
$$
|S^*| \le p\Big(1- (1-\varepsilon)(1- 1/\ell^2)\frac {\pi^2}{6k^2}\Big).
$$

Suppose first that $\ell \ge 2$. 
For large enough $k$, specifically $k \ge 1000$ , we can take $\varepsilon =.001$ as one can verify by estimating the error in the Taylor approximations. Thus we obtain the bounds of the lemma, that is $.999\pi^2(1-1/\ell^2)/6 \ge 1.23$ for $\ell \ge 2$, and $\ge 1.46$ for $\ell \ge 3$. 
For small $k$, that is $7 \le k \le 1000$ (where possibly $\varepsilon>.001$) we do a brute force computation using the definition of $S^*$ in \eqref{S*def} to confirm the estimates of the lemma.

For $\ell=1$, we use the additional assumption that $p \ge 1.0284k$, implying that $\lambda \ge .0284$. In this case, the expression  in \eqref{S*} takes on its minimum value at $\lambda=.0284$, where we obtain for $\varepsilon\le .001$, 
$$
|S^*|\le p\left(1-\frac 
{(1-\varepsilon)}{k^2}\cdot \frac{2\pi ^{2}\lambda}{(1+\lambda)^4} \right) \le p\Big(1-\frac {1/2}{k^2}\Big).
$$
Again, the inequality is confirmed numerically for small $k,p$. 
Similarly, for $p \ge 1.0654\, k$ and $\varepsilon \le .001$, we obtain $|S^*| \le p(1-\frac 1{k^2})$.

\end{proof}

\section{Exponential sums estimates for composite moduli}
Complete exponential sums enjoy the multiplicative
property
\begin{equation} \label{mult}
S(f,q)= \prod_{i=1}^r S(\lambda_i f,p_i^{m_i}),
\end{equation}
where $q=\prod_{i=1}^r p_i^{m_i}$ and the $\lambda_i$ are integers such that $\sum_{i=1}^r
\lambda_iq/p_i^{m_i}=1$, reducing their estimation to the case of prime
power moduli. 

In order to obtain non-trivial bounds we restrict our attention to polynomials $f(x)=\sum_{i=0}^k a_i x^i$ that are {\it primitive} with respect to $q$, that is, $\gcd(a_0, \dots, a_k,q)=1$, or equivalently $\deg_p(f) \ge 1$ for all primes $p|q$. If $f$ is primitive with respect to $q$, then each $\lambda_if$ in \eqref{mult} is primitive with respect to $p_i^{m_i}$ since $(\lambda_i,p_i)=1$.

\subsection{Existing Bounds}
First, for any prime power $p^m$ and non-constant mod $p$ polynomial $f$, we have the uniform bound 
of \cite{cochrane2024},
\begin{align} \label{pmboun}
|S(f,p^m)| &\le 2.85 \, p^{m(1-\frac 1k)}.
\end{align}
From this, one derives from \eqref{mult}, that for any primitive  polynomial $f$ with respect to $q$, we have $|S(f,q)| \le 2.85^{\omega(q)} q^{1-\frac 1k}$,
where $\omega(q)$ is the number of distinct prime factors of $q$. For large $\omega(q)$ one can do better with the bound of \cite{dq},
 \begin{equation} \label{qboun}
|S(f,q)|  \le e^{1.74k}q^{1-\frac 1k}, 
\end{equation}
for any primitive $f$ with respect to $q$.

 For  $p$ slightly larger than $k^2$, the constant 2.85 in \eqref{pmboun} can be replaced by 1.  Ne\v caev \cite{necaev} and Chen \cite{chen} established that for $k>2$ and $p>(k-1)^{\frac {2k}{k-2}}$, 
\begin{equation} \label{Sfpm1ub}
|S(f,p^m)| \le \ p^{m(1-\frac 1k)}.
\end{equation}
Thus for a general modulus $q$, if all of the prime factors of $q$ satisfy this condition then we obtain the very clean bound,  $|S(f,q)| \le q^{1-\frac 1k}$.  For $k=2$ it is well known that for odd $q$,  $|S(f,q)|=q^{1/2}=q^{1-\frac 1k}$, while for $q$ even, $|S(f,q) |\le \sqrt{2}\,  q^{1-\frac 1k}$.

Ne\v caev \cite{necaev}  also showed that for $k>2$ and $p>(k-1)^{\frac k{k-2}}$  one has for $m \ge 1$, 
\begin{equation} \label{nacaev}
|S(f,p^m)| \le  p^{m(1-\frac 1k)}\max _{\substack{\deg  f=k\\ \deg_p f\ge 1}}  \frac {|S(f,p)|}{p^{1-\frac 1k}}.
\end{equation}
Thus for $p$ slightly larger than $k$ we deduce from  Theorem \ref{stechkinlem} the bound
\begin{align} \label{naceav2}
 |S(f,p^m)| & \le \big(1-\tfrac 1{2k^2}\big)p^{\frac {1-m}k} \, p^m, \quad \quad  \text{for $p>\max\{(k-1)^{\frac k{k-2}},\, 1.0284 k$\}},
\end{align}
under the assumption that $\deg_p f \ge 1$, $k >2$.

Next we report on work from \cite{cochrane2024}.
Set
 \begin{equation} \label{lambdadef}
 \lambda_p:= \begin{cases} 2^{\frac {19}{17}}= 2.16992..., & \text{for $p=2$;}\\
 3^{\frac 35}= 1.93318..., & \text{for $p=3$;}\\
 p^{\frac 2{p+1}}, & \text{for $p \ge 5$.}
 \end{cases}
 \end{equation}
   For any prime $p$ and polynomial $f(x)\in \mathbb Z[x]$, define $t$ by
\begin{equation} \label{td1def}
 p^t\|f'(x).
 \end{equation}
Since $p^t$ divides the leading coefficient of $f'(x)$ we have the following bound.
\begin{lemma} \label{tbound} For any $f(x) \in \mathbb Z[x]$ with $\deg_pf \ge 1$ we have $p^t \le \deg_p f$.
\end{lemma}
\begin{theorem}\label{cochrane2024} \cite[Theorem 1.1]{cochrane2024} Let $p$ be a prime,  $f(x)\in \mathbb Z[x]$ with $\deg_p f \ge 1$, $m$ a postive integer with  $m-t\ge 2$ for $p$ odd, $m-t \ge 3$ for $p=2$. If $p \le 13$, or $p \ge 17$ and $p \le 2k-1$, then
\begin{equation} \label{thm1e}
 |S(f,p^m)| \le  \lambda_p\, p^{\frac t{k}}p^{m(1-\frac 1{k})}.
 \end{equation}
\end{theorem}

\subsection{A weak bound, valid for any non-constant function}
 The following is a very weak bound that applies  to any non-constant function. It is elementary and most likely has been observed elsewhere, but we provide a proof here for good measure.

\begin{theorem} \label{Sfqweakub1} Suppose that  $f(x)\in \mathbb Z[x]$ and $q$ is a positive integer such that $f$ is a non-constant function mod $p$ for some prime divisor $p$ of $q$ with $p^m\|q$. Then
$$
|S(f,q)| 
\le q \sqrt{1- \tfrac {4(p-1)}{p^2}\sin^2(\pi/p^m)}\le q\,\big(1-\tfrac {16(p-1)}{p^2q^2}\big).
$$
\end{theorem}
The first inequality in the lemma takes on equality for $q=p^m$ and $f(x)= x^{p^m-p^{m-1}}$, which equals $0$ mod $q$ if $p|x$ and equals $1$ mod $q$ otherwise. 
Indeed, whenever   $p^m\le k$, where $k=\deg  f$, there exists a non-constant polynomial mod $p$ of degree $k$ for which the inequality is sharp, namely  $f(x)=x^{k}+x^{p^m-p^{m-1}} -x^{k-p^{m}+p^{m-1}}$, which again is 0 or $1$ mod $q$ according as $p|x$ or not. In fact, there are examples with $q$ as large as $2^k$ for which $|S(f,q)| \approx q(1-\frac {2\pi^2}{pq^2})$; see Example \ref{huaexample2}.

For prime moduli, we improve on Theorem \ref{Sfqweakub1} for $p>1.0284 k$ in Theorem \ref{stechkinlem}.  For prime power moduli we improve on the theorem in Theorem \ref{uniformpm} for $q>k\lambda_p^k$, where
$\lambda_2=2^{\frac {19}{17}}$, $\lambda_3=3^{\frac 35}$, $\lambda_p=
p^{\frac 2{p-1}}$ for $p \ge 5$.

\begin{proof}  Consider first the case where $q=p^m$ for some prime $p$.
 Since $f(x)$ is not constant mod $p$, for any integer $c$ the congruence $f(x) \equiv c$ mod $p$ has at most $p-1$ solutions, and so the congruence $f(x) \equiv c$ mod $p^m$ has at most  $p^{m-1}(p-1)$ solutions mod $p^m$. Thus,  for the case that would maximize the size of the sum, there is a value $c$ such that $f(x)\equiv c$ mod $p^m$ for $p^{m-1}(p-1)$ values and $f(x) \equiv c+1$ (or $c-1$) mod $p^m$ for the remaining $p^{m-1}$ values mod $p^m$. In this case
\begin{align*}
|S(f,q)|^2&= \left|p^{m-1}(p-1) + p^{m-1} e_{q}(1)\right|^2\\& 
= p^{2m-2}\left|(p-1)+\cos(2\pi/q) +i\sin(2\pi/q)\right|^2\\
&=p^{2m-2}\left((p-1)^2+2(p-1)\cos(2\pi/q)+1\right)\\
&=p^{2m-2}\left(p^2-4(p-1)\sin^2(\pi/q)\right),
\end{align*}
yielding the first inquality of the lemma.

Using $\sin x \ge x-\frac {x^3}6$ and consequently $\sin^2 x \ge x^2-\frac 13 x^4$
it follows that
$$
|S(f,p)|^2 \le p^{2m}\left(1-\frac {4(p-1)\pi^2}{p^2q^2}\Big(1-\frac {\pi^2}{3q^2}\Big)\right) \le  p^{2m}\left(1-\frac {32(p-1)}{p^2q^2}\right), 
$$
for $q \ge 5$. The second inequality of the lemma now follows from $\sqrt{1-x} \le 1-\frac 12 x$.
It holds as well for $q=2,3,4$ by evaluation of $\sin(\pi/q)$.

Suppose now that $q$ is any positive integer and that $p_1$ is a prime divisor for which $f$ is a non-constant function mod $p_1$. Using the trivial bound for all other prime divisors of $q$, the lemma now follows from \eqref{mult}: 
$$
|S(f,q)| \le p_1^{m_1} \sqrt{1- \tfrac {4(p_1-1)}{p_1^2} \sin^2(\pi/p_1^m) } p_2^{m_2}\cdots p_r^{m_r}=q\sqrt{1- \tfrac {4(p_1-1)}{p_1^2} \sin^2(\pi/p_1^m) }.
$$

\end{proof}
\noindent

\section{A new exponential sum bound for composite moduli}

\begin{theorem} \label{uniformpm} For any positive integer $q$ and polynomial $f(x) \in \mathbb Z[x]$ of degree $k\ge 2$ such that $f$ is non-constant mod $p$ for some prime $p|q$, we have
\begin{equation} \label{uniformpmeqn}
|S(f, q)| \le   \Big(1-\frac 4{k^2 2^{\frac {38}{17} k}}\Big)\, q.
\end{equation}
\end{theorem}
By \eqref{mult} it suffices to prove the  theorem for prime power moduli. Indeed if  $p$ is a prime divisor of $q$ for which $f$ is non-constant mod $p$, $p^m\| q$, and \eqref{uniformpmeqn} holds for $p^m$, then we can just use the trivial bound for the remaining prime power divisors of $q$ to obtain \eqref{uniformpmeqn} for $q$. 
To establish the result for prime powers we start with the case of $p=2$ or 3, and then consider $p \ge 5$.

\subsection{The primes  $p=2$ and $p=3$} 
As one might expect, it is the prime power $2^m$ that is the extremal case for the uniform bound in \eqref{uniformpmeqn}. For $p>2$ we give sharper estimates in the lemmas below, 

\begin{lemma} \label{p2} Let $f(x)\in \mathbb Z[x]$ be a polynomial of degree $k\ge 2$ such that $f$  if non-constant mod $2$. Then for any positive integer $m$, \eqref{uniformpmeqn} holds, that is,
$$
|S(f,2^m)| \le \Big(1-\frac 4{k^2 2^{\frac {38}{17} k}}\Big)\, 2^m.
$$
\end{lemma}
\noindent An example is given in the next section, \eqref{Hualbp2}, with $|S(f,2^k)| \approx \Big(1-\frac {\pi^2}{2^{2k}}\Big)\, 2^k$. 
\begin{proof} 
Suppose first that $k=2$. If $m=1$ then $S(f,2)=0$ for a non-constant $f$ mod $2$. If $m \ge 2$ then it is well known that $|S(f,2^m)|\le \sqrt{2} \, 2^{m/2}<(1-\frac 1{4^{38/17}}) 2^m$ as desired. Assume  hereon that $k \ge 3$.
  Suppose first that 
$ m-t \le \frac {19}{17}\, k$.
 Then since $2^t \le \deg_p f \le k$ (by Lemma \ref{tbound}), we have
$
m\le \log_2 k+\tfrac {19}{17}k,
$
and so $q^2=4^m < k^2 4^{\frac {19}{17}k}$. By Theorem \ref{Sfqweakub1} with $q=2^m$ we deduce that
$$
|S(f,2^m)| \le \Big(1-\frac {4}{q^2}\Big)q \le \Big( 1- \frac 4{k^2 4^{\frac {19}{17}k}}\Big)q.
$$

Suppose now that $m-t \ge \frac {19}{17}\, k +\frac 1{17}.$  In particular, 
    $m-t \ge 3$ for $k \ge 3$.   Then by Theorem \ref{cochrane2024}, using $d_1 \le k-1$, $\lambda_p=2^{19/17}$, we have
$$
|S(f,2^m)| \le 2^{\frac {19}{17}} 2^{\frac {t-m}{d_1+1}} 2^m \le 2^{-\frac {1}{17k}} q< \Big( 1- \frac 4{k^2 4^{\frac {19}{17}k}}\Big)q,
$$
as one can verify by computation for $k \ge 3$.
\end{proof}

\begin{lemma} \label{p3} Let $f(x)\in \mathbb Z[x]$ be a polynomial of degree $k$ such that $f$ is non-constant mod $3$.  Then for any positive integer $m$, we have
$$
|S(f,3^m)| \le \Big(1-\frac {32/9}{k^2 3^{\frac {6}{5} k}}\Big)\, 3^m.
$$
\end{lemma}
\noindent
This bound is stronger than \eqref{uniformpmeqn} since $3^{6/5}\approx 3.737$, $2^{38/17}\approx 4.708$.
We give an example in the next section with $|S(f,3^m)| \approx (1-\frac {4\pi^2/3}{3^k})3^m$, with $m=\lfloor k/2 \rfloor$.
\begin{proof}  For $k=2$ we have $|S(f,3^m)| \le 3^{m/2}$ for non-constant $f$ mod $3$, which is stronger than the stated bound. Assume now that $k \ge 3$.  Suppose first that 
$ m-t \le \frac {3}{5}\, k$.
 Then since $3^t \le \deg_p f \le k$, we have
$
m\le \log_3 k+\tfrac {3}{5}k,
$
and so $q^2=9^m < k^2 9^{\frac {3}{5}k}$. By Theorem \ref{Sfqweakub1} with $q=3^m$ we deduce that
$$
|S(f,3^m)| \le \Big(1-\frac {32/9}{q^2}\Big)q \le \Big( 1- \frac {32/9}{k^2 9^{\frac {3}{5}k}}\Big)q.
$$

Suppose now that $m-t \ge \frac {3}{5}\, k +\frac 1{5}.$  In particular, 
    $m-t \ge 2$ for $k \ge 3$.   Then by the Theorem \ref{cochrane2024}, using $d_1 \le k-1$, $\lambda_p = \frac 35$, we have
$$
|S(f,3^m)| \le 3^{\frac {3}{5}} 3^{\frac {t-m}k} 3^m \le 3^{-\frac {1}{5k}} q< \Big( 1- \frac {32/9}{k^2 9^{\frac {3}{5}k}}\Big)q,
$$
as one can verify by computation for $k \ge 3$.
\end{proof}

\subsection{The case $p \ge 5$}

\begin{lemma} \label{pgeneral} Let $p$ be a prime, $f(x)\in \mathbb Z[x]$ of degree $k\ge 2$ such that $f$ is non-constant mod $p$,  and $\lambda_p$ be as given in \eqref{lambdadef}. Then for any positive integer $m$, 
$$
|S(f,p^m)| \le  \Big(1-\frac {16(p-1)}{p^2k^2 \lambda_p^{2k}}\Big)\, p^m.
$$
\end{lemma}
\noindent Note that for $p=2$ and 3, this is just a restatement of the preceding two lemmas, since $\lambda_2=2^{19/17}$, $\lambda_3=3^{3/5}$.
This lemma is of value for primes smaller than $k$. For $p$ slightly larger than $k$, the bound in \eqref{naceav2} is stronger. 

 In the next section we give examples with $|S(f,p^m)|$ of comparable size to the above upper bounds, although there is some room for improvement; see  \eqref{Hualbp2}, \eqref{mitkinextreme1}. 
The bound in the lemma improves on Theorem \ref{Sfqweakub1} when $q>k\lambda_p^k$.

\begin{proof}[Proof of Lemma \ref{pgeneral}]
As noted above, we may assume that $p \ge 5$, and so $\lambda_p=p^{\frac 2{p+1}}$.

  Case $i$: Suppose  that  $5 \le p \le 13$, or that $p \ge 17$ and $p \le 2k-1$.  Suppose first that 
$ p^{m-t} \le \lambda_p^k$, that is, $p^m \le p^t \lambda_p^k$.
 By Lemma \ref{tbound}, $p^t \le \deg_p f \le k$, and so  $q^2=p^{2m} \le k^2 \lambda_p^{2k}$. By Theorem \ref{Sfqweakub1} with $q=p^m$,  we deduce that
$$
|S(f,p^m)| \le \Big(1-\frac {16(p-1)}{p^2q^2}\Big)q \le \left( 1- \frac {16(p-1)}{p^2k^2\lambda_p^{2k}}\right)q.
$$

Suppose now that $ p^{m-t}>\lambda_p^k$.  Since $p \ge 5$ we have $\lambda_p=p^{\frac 2{p+1}}$ and $m-t > k \log_p \lambda_p=\frac {2k}{p+1}$.  If $m-t=1$, then  $p>2k-1$, and so $p \le 13$. 
Since $p^t \le k$, it follows that  $t=0$ and $m=1$, that is we have a mod $p$ sum, which we deal with in the next paragraph.  Assume now that  $m-t \ge 2$. By Theorem \ref{cochrane2024} and the fact that $\frac {m-t}k>\frac 2{p+1}$,  which implies $(m-t)(p+1)-2k \ge 1$, we have
$$
|S(f,p^m)| \le p^{\frac 2{p+1}} p^{\frac {t-m}k} p^m \le p^{-\frac {1}{(p+1)k}} q< \Big( 1- \tfrac {16(p-1)}{p^2k^2 p^{\frac {4}{p+1}k}}\Big)q,
$$
noting that since $-\log(1-\theta)< 2\theta$ for $\theta< 1/2$ the final inequality holds when $\frac {p^2}{p^2-1} k p^{\frac 4{p+1} k} \log p>32$, which holds for $k \ge 3$ and $p \ge 5$.

We are left with the case of mod $p$ sums with $5 \le p \le 13$ and $p \ge 2k+1$. 
In this case, the bound of Theorem \ref{stechkinlem}, $|S(f,p)| \le (1-\frac {1}{k^2}) p$, is stronger than what we need since $p\lambda_p^{2k}>16$, that is, $p^{1+\frac {4k}{p+1}} >16$ for $p \ge 5$, $k \ge 3$.

 Case $ii$: Suppose that $p \ge 17$ and that $p \ge 2k+1$. Then  $p>(k-1)^{\frac k{k-2}}$ for $k\ge 3$ and so by \eqref{nacaev} and Theorem \ref{stechkinlem},
$$
|S(f,p^m)| \le p^{m(1-\frac 1k)} p^{\frac 1k} \Big(1-\frac {1.2}{k^2}\Big)\le \Big(1-\frac {1.2}{k^2}\Big) p^m,
$$
which gives the desired bound since $\frac {16(p-1)}{p^2\lambda_p^{2k}}<1.2$.

\end{proof}

\begin{proof}[Completion of the Proof of Theorem \ref{uniformpm}]

As noted at the start, it suffices to prove the theorem for the case of prime powers. We have accomplished this already for $p=2$ and $p=3$, and so what remains is to prove it for $q=p^m$ with $p \ge 5$. As before, we may assume that $k \ge 3$.

Suppose first that $p>\max\{(k-1)^{\frac k{k-2}}, 1.0284 k\}$. In particular, $p \ge 11$. By \eqref{naceav2} we are good provided that $(1-\frac 1{2k^2}) \le (1-\frac 4{k^2 2^{{38k}/{17}}})$, that is $2^{\frac {38k}{17}} \ge 8$, which holds.

Suppose next that $p \le (k-1)^{\frac k{k-2}}$. By Lemma \ref{pgeneral} we are good provided that $\frac 4{k^2 2^{38k/17}}\le \frac {16(p-1)}{p^2k^2 \lambda_p^{2k}}$, that is $\frac {p^2}{p-1}\le 4(2^{\frac {19}{17}}/\lambda_p)^{2k}$. It suffices to have $(k-1)^{\frac k{k-2}} \le  \frac {16}5 (2^{\frac {38}{17}}/p^{\frac 4{p+1}})^{k}$. Now $2^{\frac {38}{17}}/p^{\frac 4{p+1}} \ge 1.61$ for $p \ge 5$ and so it suffices to have $k-1 \le (16/5)^{\frac {k-2}k} 1.61^{k-2}$ which holds for $k \ge 3$.

 Suppose finally that $p \le 1.0284 k$. In particular $5 \le p \le 1.0284 k$ and so $k \ge  5$.  As in the previous paragraph, this time it suffices to have $1.0284k \le \frac {16}5 (2^{\frac {38}{17}}/p^{\frac 4{p+1}})^k$, which holds for $k \ge 5$.
   
\end{proof}

\section{Extremal Examples of Hua and Mit'kin}\label{extremalexamples}
\begin{example} \label{huaexample2} Let $H_{k,2}(x)$ be the extremal example of Hua, \eqref{huaexample},  satisfying  $H_{k,2}(x) \equiv 0,1$ mod $2^k$ for $x$  even or odd respectively, and defined by
\begin{equation} \label{Huadisplay}
H_{k,2}(x)= \sum_{j=1}^k (-2)^{j-1} \binom xj, 
\end{equation}
where $\binom xj=x(x-1) \cdots (x-(j-1))$.
The leading coefficient $(-2)^{k-1}/k!$  has $2$-adic valuation zero whenever $k$ is a power of 2, and so for such $k$, $H_k(x)$ is of standard type.  
Then $S(H_{k,2},2^k)=2^{k-1}(e_{2^k}(0)+e_{2^k}(1))$, 
$$
\Big| S(H_{k,2},2^k)|^2= 2^{2k-2} \Big((1+\cos(2\pi/2^k))^2+\sin^2(2\pi/2^k)\Big) = 2^{2k}\cos^2(\pi/2^k),
$$
and with $p=2$, $q=2^k$,  
\begin{equation}\label{Hualbp2}
|S(H_{k,2},2^k)|=2^k \cos(\pi/2^k)=2^k\Big(1-\frac 12\Big(\frac \pi{2^k}\Big)^2+\cdots\Big)\approx q\,\Big(1-\frac {\pi^2}{pq^2}\Big) \, .
\end{equation}
\end{example}

Mit'kin \cite[Theorem 3]{mitkin86}   generalized Hua's example to arbitrary $p$ as follows.

\begin{example} Suppose that $p$ is an odd prime, $k \geq p - 1$, $\beta := \lfloor k/(p - 1)\rfloor$ and  $H_{k,p}(x) = \sum_{j=1}^k a_j \binom{x}{j}$, where
\[
a_j = \sum_{0 \leq i \leq \lfloor j/p\rfloor} (-1)^{j+i+1} \binom{j}{ip}, \quad j = 1, \dots, k.
\]
Then
\[
H_{k,p}(x) \equiv \begin{cases} 
0 \pmod{p^\beta}, & \text{if } x \equiv 0 \pmod{p}; \\
1 \pmod{p^\beta}, & \text{if } x \not\equiv 0 \pmod{p}.
\end{cases}
\]
\noindent 
It also is the case that $\nu_p(a_j) \ge \nu_p(j!)$ for all $j$ and so $H_{k,p}$ is congruent mod $p^\beta$ to a non-constant polynomial mod $p$ with integer coefficients.  However, it may not be the case that the leading coefficient is coprime to $p$.  We have
\begin{equation*}
\Big| S(H_{k,p},p^\beta)|^2=  p^{2\beta-2}\big(p^2-4(p-1)\sin^2 (\pi/p^\beta)\big)\approx p^{2\beta}\big(1-4(p-1)\pi^2/p^{2\beta+2}\big).
\end{equation*}

Thus, letting $q=p^\beta$ and writing $k=\beta(p-1)+r$ with $0 \le r \le p-2$, 
\begin{equation}\label{mitkinextreme}
|S(H_{k,p},q)|  \approx q \left(1- \frac {2\pi^2(p-1)}{p^{2(\frac {k-r}{p-1})+2}}\right).
\end{equation}
For fixed $p$ the value is optimized when $r=p-2$ where we have
\begin{equation}\label{mitkinextreme1}
|S(H_{k,p},q)|  \approx q \left(1- \frac {2\pi^2(p-1)}{p^{\frac {2k+2}{p-1}}}\right).
\end{equation}

\end{example}

\section{Weyl Estimates for incomplete exponential sums}
The state of the art Weyl exponential sum bound following from the Vinogradov Mean Value Theorem as established  by Bourgain, Demeter and Guth \cite{bdg}, and  by Wooley \cite{wooley},  can be stated as follows.

\begin{lemma} \label{weylsumlemma} Let $k\ge 2$ be an integer, and $\alpha_i \in \mathbb R$, $1 \le i \le k$. Suppose that for some $a \in \mathbb{Z}$, $s \in \mathbb{N}$ with $(a,s) = 1$, one has $|\alpha_k - \frac{a}{s}| \leq q^{-2}$. Then with $\sigma=\sigma(k)=\frac 1{k(k-1)}$, we have for any $\varepsilon>0$,
\begin{equation}\label{weylsigma}
\Bigg| \sum_{x=1}^B e( \alpha_1x + \dots + \alpha_k x^k ) \Bigg| \ll_{\varepsilon,k}
 B^{1+\varepsilon} \left( \frac{1}{s} + \frac{1}{B} + \frac{s}{B^k} \right)^{\sigma}.
\end{equation}
\end{lemma}
\noindent For \eqref{weylsigma} to be nontrivial, it is necessary (at a minimum) to have $\varepsilon<\sigma$ and so we assume that $\varepsilon<\frac 1{2k^2}$ in what follows. 
  From Lemma \ref{weylsumlemma} we deduce the following.
\begin{lemma} \label{weylsumlemma2} Let $f(x)$ be a polynomial over $\mathbb Z$ of degree $k\ge 2$, $q$ a positive integer such that $(a_k,q)=1$, $\lambda_p \in \mathbb Z$ with $1 \le \lambda_p <q$ and $\varepsilon$ a positive real. Set $d:=(\lambda,q)$. Suppose that $\varepsilon<\frac 1{2k^2}$,
$d \le qB^{-2\varepsilon k(k-1)}$ and $B>q^{\frac 1k+\varepsilon}$.
   Then
\begin{equation}
\left|\sum_{x=1}^B e_q(\lambda f(x))\right| \le c_w(\varepsilon,k)\, B^{1-\frac {\varepsilon}{2(k-1)}}, 
\end{equation}
for some constant $c_w(\varepsilon,k)$ (that we call the Weyl constant). 
\end{lemma}

\begin{proof} 
 We  apply Lemma \ref{weylsumlemma} with 
$$
\alpha_1x + \dots + \alpha_k x^k = \lambda f(x)/q, 
$$
so that $\alpha_k= \frac {\lambda a_k}q= \frac as$ where $a:=\lambda a_k/d$, $s:=q/d$, $(a,s)=1$.  Note, $|\alpha_k -\frac as| =0$. Thus, from \eqref{weylsigma} we obtain
$$
\left|\sum_{x=1}^B e_q(\lambda f(x))\right| \ll_{\varepsilon,k} B^{1+\varepsilon}\left(\tfrac dq\right)^{\frac 1{k(k-1)}} + B^{1+\varepsilon -\frac 1{k(k-1)}} + B^{1+\varepsilon - \frac 1{k-1}} \left(\tfrac qd\right)^{\frac 1{k(k-1)}}.
$$
Using $d/q <B^{-2\varepsilon k(k-1)}$,
$$
 B^{1+\varepsilon}\left(\tfrac dq\right)^{\frac 1{k(k-1)}} < B^{1+\varepsilon}B^{-2\varepsilon}= B^{1-\varepsilon}.
 $$
 Since $\varepsilon < 1/(2k^2)$,
 $$
 B^{1+\varepsilon -\frac 1{k(k-1)}}<B^{1-\varepsilon}.
 $$
 Finally, since $B>q^{\frac 1k+\varepsilon}$, implying $q<B^{\frac k{1+k\varepsilon}}$, and $\varepsilon<1/(2k^2)$, we have
 $$
 B^{1+\varepsilon - \frac 1{k-1}} q^{\frac 1{k(k-1)}}< B^{1+\varepsilon} \cdot B^{\frac {-\varepsilon k}{(k-1)(1+\varepsilon k)}} < B^{1+\varepsilon} \cdot B^{-\varepsilon -\frac {\varepsilon}{2(k-1)}},
 $$ 
 giving the result.
\end{proof}

\section{ Proof of Theorem \ref{main}}
Let $k,n,q$ be positive integers and $\varepsilon$ be a positive real with $\varepsilon<1/{2k^2}$. We may assume $k \ge 2$ for the statement is trivial when $k=1$ (taking $c(\varepsilon,k) \ge 1$).
For $1 \le i \le n$, let $f_i(x)$ be a polynomial over $\mathbb Z$ of degree $k$, 
 Suppose that the standard hypothesis holds, that is, the leading coefficient of each $f_i$ is relatively prime to $q$ and the $f_i$ are non-constant mod $p$ for all $p|q$.
Let
 $c \in \mathbb Z$, 
 and $\mathcal{B}$ be a cube as in \eqref{Cube} with edge length $B$.  
   Suppose that $B \ge c(\varepsilon,k)q^{\frac 1k+\varepsilon}$, where $c(\varepsilon,k)$ is a constant to be determined in the course of the proof. Let $e_q(\cdot)=e^{2\pi i \cdot/q}$.  The number $N$ of solutions to \eqref{diagfcong} in $\mathcal{B}$ is given by
\begin{align*} \label{Ncount}
N
&=\frac{1}{q}\sum_{\underline{x}\in \mathcal{B}} \sum_{\lambda=1}^q e_q \left(\lambda\left(\sum_{i=1}^n f_i(x_i) - c \right) \right)
\\
&= \frac{|\mathcal{B}|}{q} + \frac{1}{q} \sum_{\lambda=1}^{q-1} e_q(-\lambda c) \sum_{\underline{x} \in \mathcal{B}} e_q \left( \lambda \left( \sum_{i=1}^n f_i(x_i) \right) \right)
\\
&= \frac{B^n}{q} + \frac{1}{q} \sum_{\lambda = 1}^{q-1} e_q(-\lambda c) \prod_{i=1}^n \sum_{x_i=c_i+1}^{c_i+B} e_q \left( \lambda f_i(x_i) \right),
\end{align*}
and thus
\begin{equation} \label{Ncount}
 N= \frac{B^n}{q} + \frac{1}{q} \sum_{\lambda=1}^{q-1} e_q(-\lambda c) \prod_{i=1}^n \sum_{x_i=1}^B e_q \left( \lambda f_i(x_i + c_i) \right)= \frac {B^n}q +E,
 \end{equation}
 say. 
 
In order to bound $E$ we split the sum over $\lambda$ into three pieces $E=E_1+E_2+E_3$ depending on the size of
$d:=(\lambda,q)$. Since $\lambda<q$, $d$ is a proper divisor of $q$. Set $D:=q/d>1$, so that the exponential sum in \eqref{Ncount} over $x_i$ can be viewed as an incomplete  mod $D$ sum with polynomial $\frac {\lambda}{d} f_i(x_i+c_i)$, which is primitive with respect to $D$.
If $B >D$ we write
\begin{equation}\label{elldef}
B=\ell D +r, \quad  \text{$\ell=\lfloor B/D \rfloor$, \quad  $0 \le r < D$,}
\end{equation}
 giving
\begin{align} \label{divalg}
\Big|\sum_{x_i=1}^B e_q(\lambda f_i(x_i+c_i))\Big| \le r+ \ell \Big|\sum_{x_i=1}^{D} e_{D}(\tfrac \lambda {d} f_i(x_i+c_i))\Big|.
\end{align}

\subsection{Small $D$} Suppose that $2\le D<e^{2k^2}$. 
 For $D$ in this range  we employ the weak upper bound for complete exponential sums provided by 
 Theorem      \ref{uniformpm}, which applies since $(\lambda/d, D)=1$ and the $f_i$ satisfy the standard hypothesis:
 $$
 |S(\tfrac {\lambda}{d}f_i(x+c_i), D)| \le 
   \Big(1-\frac 4{k^2 2^{\frac {38}{17} k}}\Big)\, D.
 $$
\comments{ 
 \textcolor{orange}{The bound for Theorem 7.1 comes from the case that $p=2$, as that gives the worst bound between $p=2,3$ and $p\geq 5$. However, in the case that $m=1$, the contribution from $p=2$ is 0. Therefore, the bound is improved to at the very worst the $p=3$ or $p\geq 5$ case which would change a bound for $n$ at the end.}
 }
 Since $\ell \ge \frac {B}D-1$, that is $\ell D\ge B-D$,  we obtain from \eqref{divalg},
 \begin{align}\label{UB1}
 \left|\sum_{x_i=1}^B e_q(\lambda f_i(x_i+c_i))\right| &\le  r+ \ell  \Big(1-\frac 4{k^2 2^{\frac {38}{17} k}}\Big)\,D
  = B-\frac {4D\ell}{k^2 2^{\frac {38}{17}k}}\\ &\le B\Big(1-\frac 4{k^2 2^{\frac {38}{17} k}}\Big(1-\frac D{B}\Big)\Big)< B\Big(1-\frac {3}{k^2 2^{\frac {38}{17} k}}\Big),
\end{align}
the latter inequality following provided that $B\ge 4 e^{2k^2}$, so that $D/B \le \frac 14$.

Now, for fixed $d$ there are $\phi(D)$ values of $\lambda$ with $(\lambda,q)=d$. Thus 
letting $E_1$ denote the sum over all such $\lambda$ in \eqref{Ncount}, we have for $B\geq 4e^{2k^2}$, using $\sum_{n\le x}\phi(n)<\frac 38 x^2$ for $x \ge 5$, 
\begin{align*}
|E_1| \le \frac 1q \sum_{D|q, D<{e^{2k^2}}} \phi(D) \Big(1-\frac {3}{k^2 2^{\frac {38}{17} k}}\Big)^n B^n \le \frac {3}{8}  e^{4k^2} \Big(1-\frac {3}{k^2 2^{\frac {38}{17} k}}\Big)^n \frac {B^n}q.
\end{align*}

\subsection{Medium  $D$} Next, suppose that $e^{2k^2}\le  D<B^{2\varepsilon k(k-1)} $, that is,  $qB^{-2\varepsilon k (k-1)}<d \le qe^{-2k^2}$.  Since  $B>q^{\frac 1k+\varepsilon}$ and $\varepsilon< 1/{2k^2}$, we have
$$
D^{1+\frac 1k}<B^{2\varepsilon k(k-1)(1+\frac 1k)}<B,
$$
 and thus
$D<B D^{-1/k}$.
Then since $\ell D \le B$ we get by \eqref{divalg} and \eqref{qboun},
\begin{align} \label{UB2}
 \left|\sum_{x_i=1}^B e_q(\lambda f_i(x_i+c_i))\right|&= \left|\sum_{x_i=1}^B e_D(\tfrac {\lambda}d f_i(x_i+c_i))\right| \le D + \ell   e^{1.74 k} D^{1-\frac 1k} \notag \\&\le BD^{-1/k} +e^{1.74k}BD^{-1/k} \notag \\
 &< e^{1.8k}BD^{-1/k}. 
 \end{align}
Thus assuming $n>2k^2$, whence $\frac nk>2k$, 
\begin{align*}
|E_2| &\le \frac 1q \sum_{D|q, D \ge e^{2k^2}}\phi(D) \left(e^{1.8k}B D^{-1/k}\right)^n\\
& < \frac {B^n}q\, e^{1.8kn}\sum_{D|q, D \ge e^{2k^2}}\phi(D) D^{-\frac nk} <\frac {B^n}q\, e^{1.8kn}\sum_{D \ge e^{2k^2}} D^{1-\frac nk}\\
&< \frac {B^n}q\, e^{1.8kn}\Big(e^{2k^2(1-\frac nk)}+ \frac { e^{2k^2(2-\frac nk)}}{\frac nk-2}\Big) \le  \frac {B^n}q e^{-.2kn+4k^2}\Big(e^{-2k^2}+\tfrac 1{2k-2}\Big)\\
&
< \frac {B^n}q e^{-.2kn+4k^2}.
\end{align*}

\subsection{Large $D$}
Suppose that $D> B^{2\varepsilon k(k-1)}$, that is, $d \le qB^{-2\varepsilon k(k-1)}$.
This is the  case where $B$ may be less than $D$ and so we appeal to the Weyl estimate.
 By Lemma \ref{weylsumlemma2}, we have
\begin{align*}
|E_3| &\le \,  \frac 1q \sum_{D|q, D>B^{2\varepsilon k(k-1)}} \phi(D) \left(c_w(\varepsilon, k)B^{1-\frac {\varepsilon}{2(k-1)}} \right)^n \\ &\le c_w(\varepsilon,k)^n\,\frac {B^{n-\frac {\varepsilon n}{2(k-1)}}}q  \sum_{D|q} \phi(D) = c_w(\varepsilon,k)^n \, B^{n-\frac {\varepsilon n}{2(k-1)}},
\end{align*}  
where $c_{w}(\varepsilon,k)$ is the Weyl constant in \eqref{weylsumlemma2}.

\subsection{Putting it together}
By \eqref{Ncount}, we have $N>0$ provided that $\frac {B^n}q > \max \{2|E_1|,4|E_2|,4|E_3|\}$.  Thus it suffices to have $n>2k^2$, $B\geq 4e^{2k^2}$, 
\begin{align}\label{3ineq}
\Big(1-\frac 3{k^2 2^{\frac {38}{17} k}}\Big)^n  &< e^{-4k^2} , \quad 
e^{k(4k-.2n)}<1/4,  \ \  \text{and} \  B^{\frac {\varepsilon n}{2(k-1)}}> 4\, c_{w}(\varepsilon,k)^n\, q,
\end{align}

Since $\log(1-x)<-x$ for $0<x<1$,  the first inequality holds for $n>\frac 43 k^4 2^{\frac {38}{17}k} $. The second inequality holds for $n> 20k + \frac{7}{k}$. Since $B>q^{\frac 1k}$, the third inequality in \eqref{3ineq} holds provided that $q^{\frac {\varepsilon n}{2k(k-1)}}>4c_w(\varepsilon,k)^nq$. It suffices to have $q>(4c_w(\varepsilon,k))^{\frac {4k(k-1)}{\varepsilon}}$ and $n \ge 4k(k-1)/\varepsilon$. Indeed, in this case
$$
B^{\frac {\varepsilon n}{2(k-1)}} >q^{\frac {\varepsilon n}{2k(k-1)}}=q^{\frac {\varepsilon n}{4k(k-1)}}q^{\frac {\varepsilon n}{4k(k-1)}} \ge q \cdot (4c_w(\varepsilon,k))^n.
$$
In summary, the three conditions in \eqref{3ineq} are satisfied provided that 
\begin{align*}
q &>C(\varepsilon,k):= (4c_w(\varepsilon,k))^{\frac {4k(k-1)}{\varepsilon}}, \quad  \text{and}\\
 n&>N(\varepsilon,k):=\max\{2k^2,\,  \tfrac 43k^42^{\frac {38}{17}k},\,  20k+\tfrac 7k,\,  4k(k-1)/\varepsilon\}.
\end{align*}

Since $B \ge c(\varepsilon,k)q^{\frac 1k} \ge c(\varepsilon,k)$, the inequality $B \ge 4e^{2k^2}$ holds provided that $c(\varepsilon,k) \ge 4e^{2k^2}$. 
Since we may assume that $c_w(\varepsilon,k ) \ge 3$, it suffices to take $c(\varepsilon,k) = C(\varepsilon,k)$.
Finally,
if $q \le C(\varepsilon, k)$ then since $N(\varepsilon,k)$ is greater than the Waring number $G(k,q)$,  we have a solution to \eqref{diagfcong} in any cube with $B\ge C(\varepsilon,k)$.  Thus for all $q$ and $c$ there is a solution to \eqref{diagfcong} in any cube of size $B$ provided that $n \ge N(\varepsilon,k)$ and $B \ge c(\varepsilon,k)q^{\frac 1k +\varepsilon}$, where $c(\varepsilon,k)=(4c_w(\varepsilon,k))^{\frac {4k(k-1)}{\varepsilon}}$.

 \begin{remark}  If one imposes constraints on the modulus $q$, the uniform bound in Theorem \ref{main} can be improved. If $p=3$ is the minimal prime factor of $q$, then $2^{\frac {38}{17}k}$ can be replaced by $3^{\frac {6}{5}k}$, and if $p \ge 5$ is the minimal prime factor of $q$, replaced by $p^{\frac {2k}{p-1}}$.
 \end{remark}

\end{document}